\documentclass[11pt]{amsart}
\usepackage[utf8]{inputenc}
\usepackage[T1]{fontenc}
\usepackage[english]{babel}
\usepackage{amsmath,amssymb,amsfonts,amsthm}
\usepackage{mathtools}
\usepackage{enumitem}
\usepackage{geometry}
\usepackage{placeins,needspace,float}
\usepackage[expansion=false]{microtype}
\usepackage{tikz}
\usetikzlibrary{arrows.meta,calc,positioning,matrix}
\usepackage{pgfplots}
\pgfplotsset{compat=1.17}
\usepackage[hidelinks,hypertexnames=false]{hyperref}

\theoremstyle{plain}
\newtheorem{theorem}{Theorem}[section]
\newtheorem{lemma}[theorem]{Lemma}
\newtheorem{proposition}[theorem]{Proposition}
\newtheorem{corollary}[theorem]{Corollary}

\theoremstyle{remark}
\newtheorem{remark}[theorem]{Remark}
\theoremstyle{plain}
\newtheorem{problem}[theorem]{Problem}
\numberwithin{equation}{section}
\setlist{itemsep=2pt,topsep=7pt,parsep=2pt}
\setlist[enumerate,1]{label=\textup{(\roman*)},leftmargin=*}

\newcommand{\R}{\mathbb R}

\newcommand{\Pcal}{\mathcal P}

\newcommand{\Ccal}{\mathcal C}
\newcommand{\Dcal}{\mathfrak D}
\newcommand{\ip}[2]{\left\langle #1,#2\right\rangle}
\newcommand{\nF}[1]{\left\lVert #1\right\rVert_{\mathrm F}}
\newcommand{\nOp}[1]{\left\lVert #1\right\rVert_{\mathrm{op}}}
\newcommand{\nTr}[1]{\left\lVert #1\right\rVert_*}
\newcommand{\nn}[1]{\left\lVert #1\right\rVert}
\DeclareMathOperator{\rank}{rank}
\DeclareMathOperator{\tr}{tr}
\DeclareMathOperator{\conv}{conv}

\DeclareMathOperator{\ran}{ran}

\newcommand{\doi}[1]{\href{https://doi.org/#1}{doi:\nolinkurl{#1}}}

\title[Tensorial metric reduction]{Sharp Stability and Extremal Cross-Norms for Tensorial Metric Reduction}
\author[M. A. Facas Vicente]{M. A. Facas Vicente}
\address{University of Coimbra, CMUC, INESC-Coimbra, Department of Mathematics,
Largo D. Dinis, 3000-143 Coimbra, Portugal}
\email{vicente@mat.uc.pt}
\author[J. Vit\'oria]{Jos\'e Vit\'oria}
\address{University of Coimbra, Department of Mathematics,
Largo D. Dinis, 3000-143 Coimbra, Portugal}
\email{jvitoria@mat.uc.pt}
\thanks{M. A. Facas Vicente acknowledges financial support by the Centre for
Mathematics of the University of Coimbra (CMUC,
https://doi.org/10.54499/UID/00324/2025) under the Portuguese Foundation for
Science and Technology (FCT), Grants UID/00324/2025 and UID/PRR/00324/2025,
and is partially supported by Instituto de Engenharia de Sistemas e
Computadores de Coimbra (INESC Coimbra,
https://doi.org/10.54499/UID/00308/2025) under FCT Grant UID/00308/2025.}
\date{}
\hypersetup{
 pdftitle={Sharp Stability and Extremal Cross-Norms for Tensorial Metric Reduction},
 pdfauthor={M. A. Facas Vicente and Jos\'e Vit\'oria},
 pdfsubject={Metric reduction, real Hilbert tensor products, and sharp extremal cross-norms},
 pdfkeywords={metric reduction, cross-norm, reflection, Frobenius norm, spectral k-support norm}
}

\tikzset{
  mathfig/.style={font=\small,>=Latex,line cap=round,line join=round},
  figure point/.style={circle,fill=black,inner sep=1.45pt},
  figure label/.style={inner sep=2pt,fill=white},
}
\begin{document}

\begin{abstract}
We study when best approximation from a subset of a tensor subspace can
be reduced by the corresponding Hilbertian projection.  Over real Hilbert
tensors, exact reduction on every simple tensor line characterises the
Hilbert tensor norm; even the contractivity of the complementary
projections suffices.  For matrices, we solve the associated quantitative
extremal problem.  Let $Q_e$ be the Frobenius projection onto a simple unit
matrix and put $\kappa(\alpha)=\sup_e\|I-2Q_e\|_\alpha$.  Among all
reasonable cross-norms with $\kappa(\alpha)\leq K$, $K\geq1$, the pointwise
least norm is
\[
 \beta_K(A)=\max_{1\leq s\leq r}K^{-(s-1)}
       \left(\sum_{j=1}^{s}\sigma_j(A)^2\right)^{1/2},
 \quad r=\min\{m,n\},
\]
and the greatest is its Frobenius dual.  The exact worst distortion from
Frobenius is $\min_{1\leq s\leq r}K^{s-1}\sqrt{r/s}$, with equality at the
endpoint norms on matrices whose $r$ singular values are equal and nonzero.  No
invariance of the admissible norm is assumed.  We also compute the
reflection constants of the spectral $k$-support norms, give explicit
failures of reduction for the projective and injective norms, and show
that near-exact reduction admits no dimension-independent stability
bound.
\end{abstract}

\maketitle
\setcounter{tocdepth}{1}

\section{Introduction}

The problem considered here concerns the reduction of a best-approximation
problem to a prescribed tensor subspace: how should one project a point onto
a sphere or a ball contained in a subspace, and what remains true when the
ambient space is a tensor product equipped with a cross-norm?

This problem is related to a line of work on projections onto subspaces and
affine varieties.  Caseiro, Facas Vicente and Vit\'oria
\cite{CaseiroVicenteVitoria2019} study projection methods and the distance
between two linear varieties.  In their subsequent paper
\cite{CaseiroVicenteVitoria2021}, they treat intersections of spheres in
linear varieties.  The set-valued reduction principle and its affine version
are stated in Proposition~3.1 and Corollary~3.2 of
\cite{CaseiroVicenteVitoria2021}.  They apply to arbitrary, possibly
nonconvex subsets of a Euclidean subspace or affine subspace.  This reduction
principle provides the Euclidean framework for the problem considered here.
Those authors also identify its convex antecedents in Deutsch
\cite{Deutsch2001} and Laurent \cite{Laurent1972}.

The Hilbertian argument rests on
\begin{equation}\label{eq:intro-pythagoras}
 \|x-a\|^2=\|x-P_Mx\|^2+\|P_Mx-a\|^2,
 \quad a\in M,
\end{equation}
where $P_M$ is the orthogonal projection onto a closed subspace $M$.
Since the first term is independent of $a$, the entire set of best
approximants from a nonempty subset $A\subset M$ is unchanged when $x$
is replaced by $P_Mx$.  The assertion includes ties and empty sets of
minimisers.  The dependence on the affine centre must, however, be
retained: Remark~\ref{rem:CFV-correction} gives a counterexample to the
distance formula in Proposition~4.2 of the cited paper and
records the correctly centred identity.  This correction is distinct
from the change-of-norm problem.  There is no analogous Pythagorean
identity for an arbitrary cross-norm:
we shall give failures of reduction for both the projective and the
injective norm in $2\times2$ matrices.

A second ingredient concerns the algebra of projections.
Piziak, Odell and Hahn \cite{PiziakOdellHahn1999} discuss projections onto
sums and intersections.  Relevant operator and matrix frameworks are given
by Dunford and Schwartz \cite{DunfordSchwartz1958} and Bernstein
\cite{Bernstein2009}, together with the tensorial constructions of Light
and Cheney \cite{LightCheney1985}.  In particular, the product
$P\otimes Q$ and the Boolean sum
$P\otimes I+I\otimes Q-P\otimes Q$ have different ranges.  Their algebraic
identities do not by themselves ensure metric reduction after the norm
is changed.  Section~\ref{sec:metric} makes this distinction explicit,
and Section~\ref{sec:rigidity} identifies the complementary simple-line
projections as Boolean sums.

We vary the norm while keeping the underlying Hilbert projections fixed.
The exact question asks whether all projections onto simple tensor lines
can remain selections of best approximants for a non-Hilbertian
cross-norm.  We prove that they cannot.  Neither uniqueness of the best
approximant nor smoothness of the norm is assumed.  The argument applies
to any finite number of nonzero real Hilbert factors, including
infinite-dimensional factors on the algebraic tensor product.

The principal result is a sharp quantitative version for two factors.
For a simple Frobenius unit matrix $e$, write $Q_e$ for the projection
onto $\mathbb Re$ and $R_e=I-2Q_e$.  We prove that $\|R_e\|_\alpha$ is
exactly the least multiplicative loss incurred by choosing a best
approximant after projection onto $\mathbb Re$.  Accordingly,
\[
 \kappa(\alpha)=\sup_e\|R_e\|_\alpha
\]
measures the worst loss over the simple lines.  Given $K\geq1$, we
determine the pointwise least and greatest reasonable cross-norms with
$\kappa(\alpha)\leq K$, and the exact largest distortion from Frobenius.
No invariance is required of the admissible norms.  The extremal norms
nevertheless turn out to be orthogonally invariant.

Several classical notions provide the geometric background.  Central
proximity maps are treated by Light and Cheney
\cite[pp.~56--59]{LightCheney1985}; their relation with isometric
reflections is recorded by Baronti and Papini
\cite[Theorem~1]{BarontiPapini1989}.  Contractive complements of rank-one
projections lead to Flinn pairs
\cite[Section~3]{KaltonRandrianantoanina1994}, and reflection-based
characterisations of Hilbert spaces are considered by Ji and Wu
\cite{JiWu2014}.  Matrix isometries and tensorial projections are studied
in \cite{BotelhoJamison2008,LiTsing1990}.  Our exact rigidity statement
concerns the particular functionals prescribed by the Hilbert tensor
structure, whereas the quantitative problem concerns a uniform bound
on the resulting family of reflections.

The proof of the quantitative theorem combines an exact rank-reduction
argument with duality.  A matrix of rank $s$ can be transformed into a
simple matrix by exactly $s-1$ simple reflections.  This yields necessary
bounds in terms of the truncated Euclidean singular-value norms.  Their
weighted maximum is shown to satisfy the same reflection constraint,
which proves extremality rather than merely a norm comparison.  The
dual description uses the spectral $s$-support norms of McDonald, Pontil
and Stamos \cite{McDonaldPontilStamos2016}, also covered by the low-rank
inducing framework of Grussler and Giselsson
\cite{GrusslerGiselsson2018}.  We use their established atomic description to identify the extremal
envelopes, and recall that description in the proof.

Section~\ref{sec:problem} states the extremal problem and its solution.
Section~\ref{sec:metric} relates it to the Euclidean reduction principle,
and Section~\ref{sec:rigidity} proves exact rigidity.
Sections~\ref{sec:envelopes} and~\ref{sec:stability} prove the two
quantitative theorems.  Section~\ref{sec:support} computes the reflection
constants of spectral support norms and distinguishes finite-rank
stability from dimension-independent or infinite-dimensional conclusions.

\section{The problem and the main results}\label{sec:problem}

Throughout, all spaces and scalars are real.  If $A$ is a nonempty
subset of a normed space $X$, write
\begin{equation}\label{eq:metric-projection}
 d(x,A)=\inf_{a\in A}\|x-a\|,\quad
 \Pcal_A(x)=\{a\in A:\|x-a\|=d(x,A)\}.
\end{equation}
The metric projection $\Pcal_A$ is set-valued and may take the empty
value.  For a bounded linear projection $Q$ with range $M$, exact
reduction means
\begin{equation}\label{eq:universal-reduction}
 \Pcal_A(x)=\Pcal_A(Qx)
 \quad(x\in X,\ \varnothing\ne A\subset M).
\end{equation}
In Section~\ref{sec:metric} we distinguish this identity from the weaker
statement that each approximant obtained after projection is still
optimal, or is optimal up to a prescribed factor.

\subsection{The matrix setting}

Let $m,n\geq1$, put $r=\min\{m,n\}$, and identify
\[
 V=\R^m\otimes\R^n\simeq\R^{m\times n},
 \quad u\otimes v=uv^{\mathsf T}.
\]
We use the Frobenius pairing
$\ip{A}{B}_{\mathrm F}=\tr(A^{\mathsf T}B)$ and its norm $\nF A$.
The singular values are ordered as
$\sigma_1(A)\geq\cdots\geq\sigma_r(A)\geq0$.
A nonzero tensor is called \emph{simple} if it has rank one.
In this setting the injective and projective norms are, respectively,
\begin{equation}\label{eq:epsilon-pi}
 \varepsilon(A)=\nOp A=\sigma_1(A),\quad
 \pi(A)=\nTr A=\sum_{j=1}^{r}\sigma_j(A).
\end{equation}
The standard tensor-product terminology may be found in
\cite{Ryan2002,Schatten1950}.  A norm $\alpha$ is a \emph{reasonable
cross-norm} precisely when
\begin{equation}\label{eq:reasonable}
 \varepsilon\leq\alpha\leq\pi.
\end{equation}
In particular, $\alpha(uv^{\mathsf T})=\|u\|_2\|v\|_2$.
The dual norm, always taken with respect to Frobenius, is
\begin{equation}\label{eq:dual-norm}
 \alpha^\circ(B)=\sup_{\alpha(A)\leq1}|\ip{A}{B}_{\mathrm F}|.
\end{equation}
Since $\varepsilon^\circ=\pi$ and $\pi^\circ=\varepsilon$, duality preserves
the class of reasonable cross-norms and reverses their pointwise order.

For a simple Frobenius unit matrix $e$ define
\begin{equation}\label{eq:Q-R}
 Q_eA=\ip{A}{e}_{\mathrm F}e,\quad R_e=I-2Q_e.
\end{equation}
Thus $Q_e$ is the tensor product of the two orthogonal projections onto
the factors of $e$.  Every reasonable cross-norm makes $Q_e$
contractive, because
\[
 \alpha(Q_eA)=|\ip{A}{e}_{\mathrm F}|
             \leq\varepsilon(A)\leq\alpha(A).
\]
This does not imply contractivity of $I-Q_e$ or of $R_e$.
For any linear operator $T$ on $V$, let
$\|T\|_\alpha=\sup_{A\ne0}\alpha(TA)/\alpha(A)$, and put
\begin{equation}\label{eq:kappa-class}
 \begin{aligned}
 \kappa(\alpha)&=\sup_{e\text{ simple},\,\nF e=1}\|R_e\|_\alpha,\\[7pt]
 \Ccal_K&=\{\alpha:\varepsilon\leq\alpha\leq\pi,
                 \ \kappa(\alpha)\leq K\},\quad K\geq1.
 \end{aligned}
\end{equation}
The Frobenius norm belongs to $\Ccal_K$, so this class is nonempty.
When several norms are under consideration, $d_\alpha$ and
$\Pcal_A^\alpha$ denote the distance and metric projection computed with
$\alpha$.  Proposition~\ref{prop:comparison-constant} and
Corollary~\ref{cor:approximate-selection} show that membership of
$\Ccal_K$ is equivalent to
\begin{equation}\label{eq:main-approximation}
 \alpha(x-a)\leq Kd_\alpha(x,A)
 \quad\text{whenever }a\in\Pcal_A^\alpha(Q_ex),
\end{equation}
for every $x\in V$, every simple unit $e$, and every nonempty
$A\subset\mathbb Re$.  It is enough to test two-point sets $A$.
Such a set is a sphere in the real line $\mathbb Re$; thus the
quantitative condition still concerns the spherical reduction problem.  The direction $e$ is fixed during each approximation problem.
This is not the problem of finding a best rank-one approximation while
also optimising the direction.

\subsection{The extremal problem}

\begin{samepage}
\begin{problem}\label{prob:quant}
For a fixed $K\geq1$, determine the pointwise least and greatest
reasonable cross-norms for which \eqref{eq:main-approximation} holds, and
determine their optimal uniform comparison with the Frobenius norm.
Equivalently, determine the least and greatest elements of $\Ccal_K$
and the largest Frobenius distortion among its members.
\end{problem}
\end{samepage}

To state the answer, define
\begin{equation}\label{eq:Gs}
 \begin{aligned}
 G_s(A)&=\left(\sum_{j=1}^{s}\sigma_j(A)^2\right)^{1/2},
       \quad 1\leq s\leq r,\\[7pt]
 \beta_K(A)&=\max_{1\leq s\leq r}K^{-(s-1)}G_s(A).
 \end{aligned}
\end{equation}
Each $G_s$ is a norm, as is proved in Lemma~\ref{lem:variational};
$G_1=\varepsilon$ and $G_r=\|\cdot\|_{\mathrm F}$.
Write $\rho_s=G_s^\circ$ and $B_\gamma=\{A:\gamma(A)\leq1\}$ for the
closed unit ball of a norm $\gamma$.

\begin{samepage}
\begin{theorem}[Extremal cross-norms]\label{thm:envelopes}
For every $K\geq1$, both $\beta_K$ and $\beta_K^\circ$ belong to
$\Ccal_K$, and every $\alpha\in\Ccal_K$ satisfies
\begin{equation}\label{eq:main-envelopes}
 \beta_K(A)\leq\alpha(A)\leq\beta_K^\circ(A)
 \quad(A\in V).
\end{equation}
Consequently $\beta_K$ and $\beta_K^\circ$ are, respectively, the
pointwise least and greatest admissible norms.  Moreover,
\begin{equation}\label{eq:main-ball}
 B_{\beta_K^\circ}
   =\conv\left(\bigcup_{s=1}^{r}K^{-(s-1)}B_{\rho_s}\right).
\end{equation}
Both endpoint norms are orthogonally invariant.  Neither this
invariance nor a metric mapping property is assumed for the other
members of $\Ccal_K$.
\end{theorem}
\end{samepage}

This theorem determines the two extremal norms.  It does not assert
that every norm between them belongs to $\Ccal_K$.
To formulate the second part of the answer, set
\begin{equation}\label{eq:distortion-def}
 \Dcal_r(K)=\sup_{\alpha\in\Ccal_K}
 \max\left\{
     \sup_{A\ne0}\frac{\alpha(A)}{\nF A},\,
     \sup_{A\ne0}\frac{\nF A}{\alpha(A)}\right\}.
\end{equation}
The notation anticipates that the answer depends on $m,n$ only through
$r$.  The tensor identification and Frobenius norm remain fixed;
\eqref{eq:distortion-def} is not a Banach--Mazur distance.

\begin{samepage}
\begin{theorem}[Sharp stability]\label{thm:sharp}
For all $m,n\geq1$ and $K\geq1$,
\begin{equation}\label{eq:sharp-value}
 \Dcal_r(K)=\min_{1\leq s\leq r}K^{s-1}\sqrt{\frac rs}.
\end{equation}
The endpoint norms of Theorem~\ref{thm:envelopes} attain the two extreme
ratios, in opposite directions, at every matrix whose $r$ singular
values are equal and nonzero.  For any matrix of rank $t\geq1$, every
$\alpha\in\Ccal_K$ also satisfies the intrinsic-rank bounds
\begin{equation}\label{eq:rankwise-main}
 \Dcal_t(K)^{-1}\nF A\leq\alpha(A)\leq\Dcal_t(K)\nF A.
\end{equation}
\end{theorem}
\end{samepage}

Theorems~\ref{thm:envelopes} and~\ref{thm:sharp} are proved in
Sections~\ref{sec:envelopes} and~\ref{sec:stability}.  Proposition~\ref{prop:uniformity}
shows that their endpoint norms have the metric mapping property on
real Hilbert factors, so the constants do not change if that additional
condition is imposed.  Before proving these results, we make the link
with the initial approximation problem precise and establish the exact
rigidity theorem.

\section{Metric reduction for a fixed projection}
\label{sec:metric}

\subsection{The Hilbertian reduction}

The finite-dimensional set-valued statement recalled here is
\cite[Proposition~3.1]{CaseiroVicenteVitoria2021}; the affine version is
\cite[Corollary~3.2]{CaseiroVicenteVitoria2021}.  We include the argument
in Hilbert space to fix the convention on nonattainment and to separate
this known principle from the change-of-norm problem.

\begin{figure}[H]
\centering
\begin{tikzpicture}[mathfig,x=1cm,y=1cm]
  \fill[black!3] (-3.60,-.72)--(2.75,-.72)--(3.48,.60)--(-2.87,.60)--cycle;
  \draw[black!45,line width=.45pt]
    (-3.60,-.72)--(2.75,-.72)--(3.48,.60)--(-2.87,.60)--cycle;
  \coordinate (a) at (-2.05,0);
  \coordinate (q) at (1.25,0);
  \coordinate (x) at (1.25,2.10);
  \draw[line width=.8pt] (a)--(q);
  \draw[line width=.8pt] (a)--(x);
  \draw[densely dashed,line width=.65pt] (q)--(x);
  \draw[line width=.45pt] ($(q)+(-.18,0)$)--++(0,.18)--++(.18,0);
  \foreach \p in {a,q,x} \node[figure point] at (\p) {};
  \node[below=6pt] at (a) {$a$};
  \node[below=6pt] at (q) {$q$};
  \node[above=5pt] at (x) {$x$};
  \node at (3.06,.15) {$M$};
  \node[figure label,right=9pt] at ($(q)!.55!(x)$) {$x-q\perp M$};
\end{tikzpicture}
\caption{Hilbertian reduction: $a\in A\subset M$ and $q=P_Mx$.
The term $\|x-q\|^2$ in \eqref{eq:intro-pythagoras} is independent of
$a$.  No assumption on convexity or attainment is needed.}
\label{fig:reduction}
\end{figure}
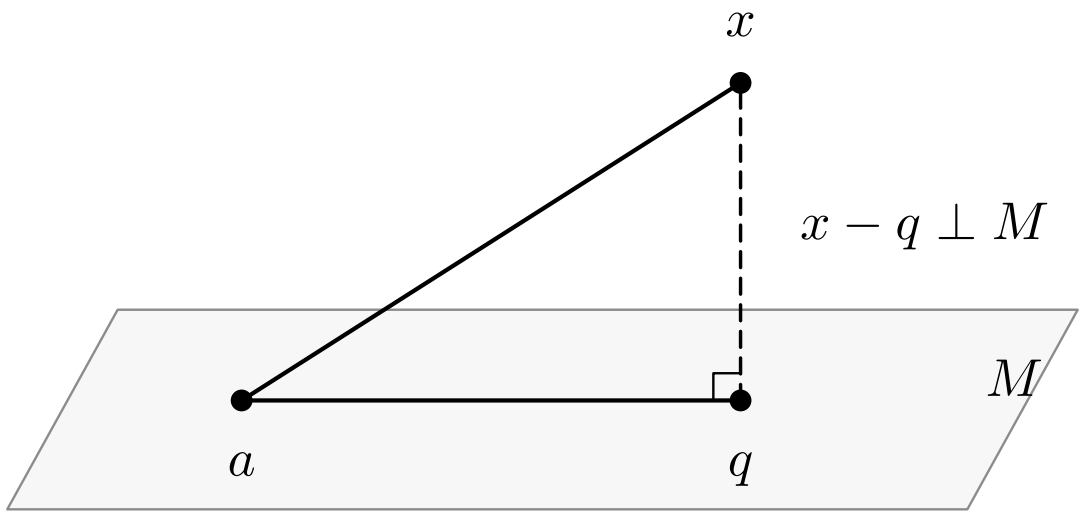

Let $M$ be a closed subspace of a real Hilbert space, let
$\varnothing\ne A\subset M$, and put $q=P_Mx$.  The decomposition
$x-a=(x-q)+(q-a)$ is orthogonal for every $a\in A$.  Pythagoras gives
\eqref{eq:intro-pythagoras}; taking infima, and comparing individual
minimisers, gives
\begin{equation}\label{eq:hilbert-reduction}
 d(x,A)^2=d(x,M)^2+d(P_Mx,A)^2,\quad
 \Pcal_A(x)=\Pcal_A(P_Mx).
\end{equation}
The same argument applies to a closed affine subspace $L=c+M$, with
$P_Lx=c+P_M(x-c)$ and $d(x,L)$ in place of $d(x,M)$.
Figure~\ref{fig:reduction} shows the orthogonal decomposition.

For completeness, suppose that $M\ne\{0\}$, $c\in M$ and $t>0$.
Writing $q=P_Mx$, the sphere and the closed ball
\[
 S_M(c,t)=\{a\in M:\nn{a-c}=t\},\quad
 B_M(c,t)=\{a\in M:\nn{a-c}\leq t\}
\]
have the metric projections
\begin{equation}\label{eq:sphere-projection}
 \Pcal_{S_M(c,t)}(x)=
 \begin{cases}
 \left\{c+t\dfrac{q-c}{\nn{q-c}}\right\},&q\ne c,\\[7pt]
 S_M(c,t),&q=c,
 \end{cases}
\end{equation}
and
\begin{equation}\label{eq:ball-projection}
 \Pcal_{B_M(c,t)}(x)=
 \begin{cases}
 \{q\},&\nn{q-c}\leq t,\\[7pt]
 \left\{c+t\dfrac{q-c}{\nn{q-c}}\right\},&\nn{q-c}>t.
 \end{cases}
\end{equation}
Indeed, if $u=q-c\ne0$ and $a=c+tv$ with $\|v\|=1$, then
\[
 \|q-a\|^2=\|u\|^2+t^2-2t\langle u,v\rangle
          \geq(\|u\|-t)^2,
\]
with equality precisely when $v=u/\|u\|$.  If $u=0$, all points of the
sphere have the same distance.  For the ball, $q$ itself is the unique
minimiser when it belongs to the ball.  Otherwise
$\|u-(a-c)\|\geq\|u\|-\|a-c\|\geq\|u\|-t$, with equality precisely
at the point in \eqref{eq:ball-projection}.  These observations prove
both formulas, including the set-valued case at the centre.
More generally, if $L=c+M$ is affine, $M\ne\{0\}$ and
$S=\{y\in L:\|y-c\|=t\}$, then
\begin{equation}\label{eq:centred-sphere-distance}
 d(x,S)^2=\|x-c\|^2+t^2-2t\|P_M(x-c)\|.
\end{equation}
Indeed, write $x-c=P_M(x-c)+(I-P_M)(x-c)$ and use the
preceding minimum within $M$.  The formula remains valid when
$P_M(x-c)=0$, without a separate limiting convention.

\begin{remark}[A correction to a distance formula of Caseiro--Facas Vicente--Vit\'oria]
\label{rem:CFV-correction}
The distance formula in \cite[Proposition~4.2]{CaseiroVicenteVitoria2021}
is false as written, even with the Euclidean norm and under its stated
nontrivial-intersection hypothesis.  To see this, for $a\in\R$ take
\[
 c_1=(a-1,0,0),\quad c_2=(a+1,0,0),\quad
 r_1=r_2=\sqrt2,\quad p=(a,1,0).
\]
The two spheres have nontrivial intersection because
$|r_1-r_2|=0<2<2\sqrt2=r_1+r_2$.  Their intersection is
\[
 S=\{(a,y,z):y^2+z^2=1\}.
\]
It has centre $c_*=(a,0,0)$, radius $t_*=1$, and affine hull
$L=c_*+M$, where $M=\{0\}\times\R^2$.
In particular, $p\in S$, and $p$ is not on the line through the two
original centres.  Thus the proposition applies to this configuration,
and the true squared distance is $d(p,S)^2=0$.

Put $q=P_M(p-c_*)$.  In the notation just introduced, the expression
asserted in the cited proposition is
\begin{equation}\label{eq:CFV-incorrect}
 E(p)=\|p\|^2+t_*^2-
             \frac{2t_*}{\|q\|}\langle p,q\rangle.
\end{equation}
Here $q=(0,1,0)$, so \eqref{eq:CFV-incorrect} gives
$E(p)=a^2$.  In particular, $a=1$ gives $1$ instead of $0$;
translations make the discrepancy arbitrarily large.
The failure is the omission of the affine centre, not a failure of
existence, a vanishing denominator, or a degeneracy of the spheres.
The correct identity is
\begin{equation}\label{eq:CFV-corrected}
 d(p,S)^2=\|p-c_*\|^2+t_*^2-2t_*\|P_M(p-c_*)\|,
\end{equation}
which is \eqref{eq:centred-sphere-distance}.  Equivalently, when $q\ne0$,
one must replace $p$ by $p-c_*$ in both occurrences of $p$ on the
right-hand side of \eqref{eq:CFV-incorrect}.

This counterexample refutes the stated formula in the cited published article \cite{CaseiroVicenteVitoria2021}, rather than every
result of that article.  In particular, it leaves the
reduction principle of Proposition~3.1 intact; the correctly centred
identity is also consistent with Proposition~4.1 of the same article.
\end{remark}

\subsection{Projection algebra and Boolean sums}\label{subsec:boolean}

The following classical identities explain the projection-theoretic
aspect of the problem.  They concern the Hilbert structure, not an arbitrary
replacement norm; see \cite{Bernstein2009,DunfordSchwartz1958} for the
operator framework and \cite{LightCheney1985,PiziakOdellHahn1999} for
sums, intersections and tensorial constructions.

For orthogonal projections $E,F$ on a real Hilbert space,
\begin{equation}\label{eq:projection-order}
 \ran E\subset\ran F
 \quad\Longleftrightarrow\quad FE=E
 \quad\Longleftrightarrow\quad EF=E
 \quad\Longleftrightarrow\quad E\leq F,
\end{equation}
where the last inequality is the order on self-adjoint operators.
Indeed, range inclusion is equivalent to $FE=E$, and taking adjoints
gives $EF=E$.  Under these identities, $F-E$ is an orthogonal
projection and hence is positive.  Conversely, if $E\leq F$ and
$x=Ex$, then $\|x\|^2\leq\langle Fx,x\rangle=\|Fx\|^2\leq\|x\|^2$.
The orthogonal decomposition $x=Fx+(I-F)x$ therefore gives $Fx=x$.

\begin{samepage}
\begin{lemma}[Boolean sum of commuting projections]\label{lem:boolean}
Let $E,F$ be commuting orthogonal projections on a real Hilbert space.
Then $EF$ and
\begin{equation}\label{eq:boolean-sum}
 E\mathbin{\boxplus}F:=E+F-EF=I-(I-E)(I-F)
\end{equation}
are the orthogonal projections onto $\ran E\cap\ran F$ and
$\ran E+\ran F$, respectively.  In particular, the latter sum is closed.
\end{lemma}
\end{samepage}

\begin{proof}
Commutativity shows that $EF$ is self-adjoint and idempotent.  Its range
is contained in both ranges, and it fixes their intersection.
The same argument applies to $(I-E)(I-F)$, so the last operator in
\eqref{eq:boolean-sum} is an orthogonal projection.  Its image is
contained in $\ran E+\ran F$, since
$(E+F-EF)x=Ex+F(I-E)x$.  It fixes both $\ran E$ and $\ran F$,
and therefore its range equals their sum.  A bounded projection has
closed range.
\end{proof}

For orthogonal projections $P$ on $H_1$ and $Q$ on $H_2$, the
operators $E=P\otimes I$ and $F=I\otimes Q$ commute on
$H_1\widehat\otimes_2 H_2$.  Their product is $P\otimes Q$, whereas
\begin{equation}\label{eq:tensor-boolean}
 (P\otimes I)\mathbin{\boxplus}(I\otimes Q)
    =P\otimes I+I\otimes Q-P\otimes Q.
\end{equation}
The product projects onto
$\overline{\ran P\otimes\ran Q}$.  The Boolean sum projects onto
\[
 \overline{\ran P\otimes H_2}
       +\overline{H_1\otimes\ran Q}.
\]
These assertions also follow by decomposing each factor into the range
and kernel of its projection, giving four orthogonal tensor blocks.
The displayed sum need not be direct.  Thus \eqref{eq:tensor-boolean}
is not a formula for the projection onto
$\overline{\ran P\otimes\ran Q}$.
The polynomial identity defining the Boolean sum persists when the
norm changes, provided the operators are defined and bounded there;
its contractivity and its best-approximation properties do not follow
from that identity.

\subsection{Reduction for a fixed projection}

Let $Q$ be a bounded linear projection on a real normed space $X$,
with $M=\ran Q\ne\{0\}$ and $N=\ker Q$.
We say that $Q$ has the \emph{universal metric reduction property} when
\eqref{eq:universal-reduction} holds.  The terminology includes equality
of all ties and of all possible empty sets of minimisers.

\begin{samepage}
\begin{proposition}\label{prop:radial}
The following statements are equivalent.
\begin{enumerate}
\item $Q$ satisfies \eqref{eq:universal-reduction}.
\item For $x\in X$ and $a,b\in M$,
\begin{equation}\label{eq:order}
 \nn{x-a}\leq\nn{x-b}
 \quad\Longleftrightarrow\quad
 \nn{Qx-a}\leq\nn{Qx-b}.
\end{equation}
\item For every $n\in N$ there is a strictly increasing function
$\phi_n:[0,\infty)\to[0,\infty)$ such that
\begin{equation}\label{eq:radial-fibres}
 \nn{m+n}=\phi_n(\nn{m}),\quad m\in M.
\end{equation}
\end{enumerate}
\end{proposition}
\end{samepage}

\begin{proof}
For $A=\{a,b\}$, membership of $a$ in $\Pcal_A(x)$ is exactly the
left-hand inequality in \eqref{eq:order}.  Thus (i) implies (ii).

Conversely, a point minimises the distance to an arbitrary $A$ if and
only if it is no farther away than every other point of $A$.  This
proves the converse without any assumption that an infimum is attained.

Write $x=m_0+n$.  As $a,b$ range over $M$, the vectors
$u=m_0-a$ and $v=m_0-b$ range independently over $M$.
Condition~(ii) is therefore equivalent to
\[
 \nn{u+n}\leq\nn{v+n}\quad\Longleftrightarrow\quad\nn{u}\leq\nn{v}.
\]
Equal values of $\nn{u}$ give equal values of $\nn{u+n}$, and unequal
values give the same strict order.  Since $M\ne\{0\}$, every
nonnegative radius is represented in $M$.  This defines $\phi_n$ and
proves (iii).  The reverse implication is immediate.
\end{proof}

The strict increase in Proposition~\ref{prop:radial} cannot be omitted.
For example, if $X=M\oplus_p N$ with $1\leq p<\infty$, the coordinate
projection onto $M$ satisfies \eqref{eq:universal-reduction}, because
$\nn{m+n}=(\nn{m}^p+\nn{n}^p)^{1/p}$.  In an $\ell_\infty$ sum,
flat portions of the radial functions may introduce additional
minimisers.  Consequently a single reducing subspace does not
characterise Hilbertian geometry.

\subsection{The optimal comparison constant}

For a nonzero bounded projection $Q$ of rank one, define
\begin{equation}\label{eq:CQ}
 C(Q)=\sup\left\{
 \frac{\nn{x-a}}{\nn{x-b}}:
 \begin{array}{l}
 x\in X,\ a,b\in\ran Q,\ x\ne b,\\[7pt]
 \nn{Qx-a}\leq\nn{Qx-b}
 \end{array}\right\}.
\end{equation}

\begin{samepage}
\begin{proposition}\label{prop:comparison-constant}
For every bounded rank-one projection on a real normed space,
\begin{equation}\label{eq:CQ-reflection}
 C(Q)=\nn{I-2Q}.
\end{equation}
\end{proposition}
\end{samepage}

\begin{proof}
Choose a nonzero $e\in\ran Q$.  We may write
$x-b=n+te$ and $x-a=n+se$, with $n\in\ker Q$.
The condition in \eqref{eq:CQ} is $|s|\leq|t|$.
If $t\ne0$, set $\lambda=(1+s/t)/2\in[0,1]$.  Then
\[
 n+se=\lambda(n+te)+(1-\lambda)(n-te),
 \quad n-te=(I-2Q)(n+te).
\]
Since $(I-2Q)^2=I$, its operator norm is at least one.  The triangle
inequality and homogeneity therefore give
\[
 \nn{x-a}\leq\nn{I-2Q}\,\nn{x-b}.
\]
If $t=0$, then $s=0$ and the same conclusion holds.
For the reverse inequality, take $b=0$ and $a=2Qx$ for any $x\ne0$.
The projected distances are equal, and the corresponding quotient is
$\nn{(I-2Q)x}/\nn{x}$.  Taking the supremum proves the result.
\end{proof}

\begin{samepage}
\begin{corollary}\label{cor:approximate-selection}
Let $Q$ be a bounded rank-one projection, $A\subset\ran Q$ nonempty,
and $a\in\Pcal_A(Qx)$.  Then
\begin{equation}\label{eq:approximate-selection}
 \|x-a\|\leq C(Q)d(x,A).
\end{equation}
The constant $C(Q)$ cannot be decreased if the assertion is required
for all such $x,A,a$.
\end{corollary}
\end{samepage}

\begin{proof}
If $x\in A$, then $Qx=x$ and $a=x$, so the conclusion holds.
Otherwise every $b\in A$ is different from $x$.  The minimality of $a$
for $Qx$ and \eqref{eq:CQ} give
$\|x-a\|\leq C(Q)\|x-b\|$.  Taking the infimum over $b$ proves
\eqref{eq:approximate-selection}, even if the infimum is not attained.
Conversely, for each triple in \eqref{eq:CQ}, take $A=\{a,b\}$.
Then $a\in\Pcal_A(Qx)$ and $d(x,A)\leq\|x-b\|$, so any constant in
\eqref{eq:approximate-selection} also bounds every quotient in
\eqref{eq:CQ}.
\end{proof}

For a fixed projection, $C(Q)=1$ need not imply
\eqref{eq:universal-reduction}.  In $X=\R^2$ with the maximum norm,
take $Q(s,t)=(s,0)$, $x=(0,1)$ and $A=\{(0,0),(1,0)\}$.
The reflection is an isometry and both points minimise the distance
from $x$, whereas only $(0,0)$ minimises the distance from $Qx$.
The centrality identity
\[
 \nn{n+m}=\nn{n-m},\quad n\in\ker Q,\quad m\in\ran Q,
\]
is equivalent to $I-2Q$ being an isometry
\cite[Theorem~1]{BarontiPapini1989}; it does not enforce strict increase
of the functions in \eqref{eq:radial-fibres}.

\section{Exact rigidity for real Hilbert tensors}
\label{sec:rigidity}

Let $H_1,\ldots,H_d$ be nonzero real Hilbert spaces, with $d\geq1$, and
let $V=H_1\otimes\cdots\otimes H_d$ be their algebraic tensor product.
The Hilbert tensor inner product is specified by
\[
 \ip{x_1\otimes\cdots\otimes x_d}{y_1\otimes\cdots\otimes y_d}_2
 =\prod_{j=1}^d\ip{x_j}{y_j}.
\]
Let $\alpha$ be any norm on $V$ satisfying the cross-norm identity
\begin{equation}\label{eq:cross-only}
 \alpha(x_1\otimes\cdots\otimes x_d)=\prod_{j=1}^d\nn{x_j}.
\end{equation}
For a simple Hilbert unit tensor $e$, define $Q_e$ and $R_e$ as in
\eqref{eq:Q-R}, using the Hilbert tensor pairing.

\begin{samepage}
\begin{lemma}\label{lem:rotations}
Let $E$ be finite-dimensional Euclidean space with a norm $N$, and let
$L\subset E$ be a two-dimensional subspace.  If $I-Q_v$ is contractive
for $N$ for every Euclidean unit $v\in L$, every Euclidean rotation in
$L$, extended by the identity on $L^\perp$, is an isometry for $N$.
\end{lemma}
\end{samepage}

\begin{proof}
Fix orthonormal vectors $a,b\in L$ and write
\[
 a(t)=\cos t\,a+\sin t\,b,\quad
 v(t)=-\sin t\,a+\cos t\,b.
\]
For $w\in L^\perp$, $h\geq0$, $\theta\in\R$ and a positive integer
$p$, let
\[
 T_p=(I-Q_{v(\theta)})(I-Q_{v((p-1)\theta/p)})
       \cdots(I-Q_{v(\theta/p)}).
\]
Each factor is contractive, and direct projection in $L$ gives
\[
 T_p(w+ha)=w+h\left(\cos\frac\theta p\right)^p a(\theta).
\]
For sufficiently large $p$, the cosine is positive, and
$p\log\cos(\theta/p)\longrightarrow0$.  Hence the coefficient tends to
one.  All norms on $E$ are continuous in the Euclidean topology, so $N(w+ha(\theta))\leq N(w+ha)$.
Applying the same argument with initial direction $a(\theta)$ and
angle $-\theta$ gives equality.  Every vector of $E$ has the displayed
form for an appropriate choice of initial direction, so the assertion
follows.
\end{proof}

\begin{samepage}
\begin{theorem}[Tensorial rigidity]\label{thm:rigidity}
Under \eqref{eq:cross-only}, the following conditions are equivalent.
\begin{enumerate}
\item $\alpha(z)=\nn{z}_2$ for every $z\in V$.
\item $\alpha((I-Q_e)z)\leq\alpha(z)$ for all $z$ and all simple unit $e$.
\item $Q_ez$ is a best approximant to $z$ in $\R e$, for all $z,e$.
\item $\alpha(w-e)=\alpha(w+e)$ whenever $w\in\ker Q_e$ and $e$ is
simple and unit.
\item Every $Q_e$ has universal metric reduction on its range.
\end{enumerate}
\end{theorem}
\end{samepage}

\begin{proof}
Condition~(i) implies all the others by Hilbertian orthogonality.
For the equivalence of (ii) and (iii), observe that
\[
 (I-Q_e)(z-te)=z-Q_ez,\quad t\in\R.
\]
If (ii) holds, this proves minimality; if (iii) holds, comparison with
$t=0$ gives (ii).

For $t>0$, apply (iv) to $w/t$ and multiply by $t$.  This gives
$\alpha(w-te)=\alpha(w+te)$; the same identity for $t<0$ follows by
interchanging the two sides, and $t=0$ is immediate.
Thus $R_e$ is an isometry and
$I-Q_e=(I+R_e)/2$ is contractive, proving (ii).
Condition~(v), applied to the two-point sphere $\{-e,e\}$ and a point
$w\in\ker Q_e$, gives (iv).
It remains to prove (ii)$\Rightarrow$(i).

First suppose that all factors are finite-dimensional, and choose
orthonormal bases.  Their products form an orthonormal tensor basis
$(E_{\boldsymbol i})$.  Join two multiindices by an edge when they
differ in exactly one coordinate.  Every nonzero vector in the plane spanned
by the corresponding basis tensors is simple.  By
Lemma~\ref{lem:rotations}, rotations in each such plane preserve
$\alpha$.

The graph is connected: one can change any multiindex into any other
by changing one coordinate at a time.  If there is only one vertex,
the assertion follows directly from \eqref{eq:cross-only}.
Otherwise choose a rooted spanning tree.  At a leaf with coefficient
$c$ and parent coefficient $b$, a plane rotation changes $(b,c)$ into
$(\sqrt{b^2+c^2},0)$; when both coefficients vanish no rotation is
needed.  All other coordinates are fixed.  Remove that leaf and repeat.
After finitely many steps the tensor is
$\|z\|_2E_{\boldsymbol i_0}$, since Euclidean norm has been preserved.  All steps preserve $\alpha$, and
$\alpha(E_{\boldsymbol i_0})=1$ by \eqref{eq:cross-only}.  Hence
$\alpha(z)=\nn{z}_2$.

For arbitrary Hilbert factors, every algebraic tensor belongs to a
product of finite-dimensional subspaces.  The restriction of $\alpha$
and the projections in those subspaces satisfy the same hypotheses.
The finite-dimensional argument therefore applies to each tensor.
\end{proof}

When these conditions hold, the completion of $(V,\alpha)$ is
canonically the Hilbert tensor product.  Theorem~\ref{thm:rigidity}
does not require existence or uniqueness of nearest points to general
closed sets.  Its hypothesis (iii) prescribes only one particular
best approximant on each simple line.

\begin{samepage}
\begin{corollary}\label{cor:one-line}
Suppose additionally that $\alpha$ is invariant under orthogonal
transformations in each factor.  If condition~(ii), (iii), (iv), or (v)
of Theorem~\ref{thm:rigidity} holds for one simple unit tensor and all
ambient vectors, then $\alpha$ is Hilbertian.
\end{corollary}
\end{samepage}

\begin{proof}
Orthogonal transformations in the factors act transitively on simple
unit tensors and conjugate their projections.  The stated property
therefore holds for every simple unit tensor.
\end{proof}

Uniform cross-norms have the invariance required in this corollary:
apply the metric mapping property first to the orthogonal operators
and then to their inverses.  The prescribed complement condition in
Theorem~\ref{thm:rigidity} is related to the usual Flinn-pair condition
\cite[Section~3]{KaltonRandrianantoanina1994}; the tensorial argument
above uses the fixed Hilbert functionals $z\mapsto\ip{z}{e}_2$.

For two factors the complementary projections in
Theorem~\ref{thm:rigidity} are precisely a family of the Boolean sums
in \eqref{eq:tensor-boolean}.  If $e=u\otimes v$ with $u,v$ unit and
$P_u,P_v$ the corresponding one-dimensional orthogonal projections,
then
\begin{equation}\label{eq:boolean-complement}
 \bigl((I-P_u)\otimes I\bigr)\mathbin{\boxplus}
       \bigl(I\otimes(I-P_v)\bigr)
       =I-P_u\otimes P_v=I-Q_e.
\end{equation}
Consequently, requiring these Boolean sums to remain contractive for
all $u,v$ already forces the Hilbert tensor norm.  This is the precise
link between the Boolean-sum calculations and the metric rigidity proved here.

\subsection{Failure for the projective and injective norms}

The distinction between $Q_e$ and its complement is already visible in
$\R^{2\times2}$.  Put
\[
 Z=\begin{pmatrix}0&1\\[7pt]1&1\end{pmatrix},\quad e=E_{11}.
\]
Then $Q_eZ=0$.  For the projective norm,
\[
 \pi(Z)=\sqrt5>2=\pi(Z+E_{11}),
\]
whereas $0$ is strictly closer to $Q_eZ$ than $-E_{11}$.
Thus reduction fails for the sphere
$\{0,-E_{11}\}$ in $\R E_{11}$, centred at $-E_{11}/2$ with radius
$1/2$.  For the injective norm,
\[
 \varepsilon(Z)=\frac{1+\sqrt5}{2}>\sqrt2
                 =\varepsilon(Z-E_{11}),
\]
so reduction fails for the sphere $\{0,E_{11}\}$ as well.
For verification, the eigenvalues of $Z$ are $(1\pm\sqrt5)/2$;
$Z+E_{11}$ has eigenvalues $2,0$; and $(Z-E_{11})^2=2I$.
The displayed values therefore follow by summing, or maximising, the
absolute eigenvalues.  The same comparisons disprove reduction for the
closed intervals joining the respective two points: after projection
$0$ is the unique nearest point, while before projection the other
endpoint is closer than $0$.
Thus contractivity of $Q_e$, even when it is the tensor product of
orthogonal projections in Euclidean factors, does not settle the
reduction problem.

\begin{remark}[The scope of the Euclidean reduction principle]
\label{rem:CFV-scope}
The preceding counterexamples also delimit the projection methods in
\cite{CaseiroVicenteVitoria2019,CaseiroVicenteVitoria2021}:
their Euclidean hypotheses cannot be replaced by the assertion that the
same algebraic projector is contractive for a reasonable cross-norm.
The obstruction occurs for both extremal tensor norms and already for
a two-point sphere or a closed interval in a prescribed simple line.
It is therefore not caused by the general difficulties of low-rank
approximation.  These examples disprove the proposed change-of-norm
extension, not the Euclidean reduction principle itself.
\end{remark}

\section{Rank reduction and the extremal envelopes}
\label{sec:envelopes}

We now prove Theorem~\ref{thm:envelopes}.  No invariance of the
admissible norm is used.  The singular value decomposition serves only
to choose reflecting directions in the fixed Euclidean matrix space.

\subsection{Reflections and duality}

\begin{samepage}
\begin{lemma}\label{lem:reflection-basic}
For every simple Frobenius unit matrix $e$,
\begin{equation}\label{eq:reflection-basic}
 R_e^2=I,\quad R_e^{\mathsf *}=R_e,\quad
 \nF{R_eA}=\nF A,\quad
 |\rank(R_eA)-\rank A|\leq1,
\end{equation}
where $\mathsf *$ denotes the Frobenius adjoint.
For every norm $\alpha$ on $V$,
\begin{equation}\label{eq:kappa-duality}
 \kappa(\alpha^\circ)=\kappa(\alpha).
\end{equation}
\end{lemma}
\end{samepage}

\begin{proof}
The identity $Q_e^2=Q_e=Q_e^{\mathsf *}$ gives the first three assertions.
Since $R_eA=A-2\ip{A}{e}_{\mathrm F}e$ and $e$ has rank one,
$\rank(R_eA)\leq\rank A+1$.  Apply this inequality to $R_eA$ and use
$R_e^2=I$ to obtain the reverse rank bound.

For completeness, if $T=T^{\mathsf *}$, the defining duality gives
\begin{align*}
 \|T\|_{\alpha^\circ}
 &=\sup_{\alpha^\circ(B)\leq1}\sup_{\alpha(A)\leq1}
                      |\ip{A}{TB}_{\mathrm F}|\\[7pt]
 &=\sup_{\alpha(A)\leq1}\sup_{\alpha^\circ(B)\leq1}
                      |\ip{TA}{B}_{\mathrm F}|\\[7pt]
 &=\sup_{\alpha(A)\leq1}\alpha(TA)=\|T\|_\alpha.
\end{align*}
Here the last equality uses the finite-dimensional identity
$\alpha^{\circ\circ}=\alpha$.  Take $T=R_e$ and then the supremum over
$e$ to prove \eqref{eq:kappa-duality}.
\end{proof}

\subsection{The rank-constrained support functions}

\begin{samepage}
\begin{lemma}\label{lem:variational}
For $1\leq s\leq r$,
\begin{equation}\label{eq:Gs-variational}
 G_s(A)=\max\left\{|\ip{A}{B}_{\mathrm F}|:
                   \rank B\leq s,\ \nF B\leq1\right\}.
\end{equation}
In particular, $G_s$ is a norm, and
\begin{equation}\label{eq:rho-atomic}
 B_{\rho_s}=\conv\{B:\rank B\leq s,\ \nF B\leq1\},
 \quad \rho_s=G_s^\circ.
\end{equation}
\end{lemma}
\end{samepage}

\begin{proof}
Let $L$ be the column space of $B$ and let $P_L$ be its Euclidean
orthogonal projection.  Then
\[
 |\ip{A}{B}_{\mathrm F}|=|\ip{P_LA}{B}_{\mathrm F}|
       \leq\nF{P_LA}\nF B.
\]
If $\dim L\leq s$, the spectral decomposition of $AA^{\mathsf T}$
gives
\[
 \nF{P_LA}^{2}=\tr(P_LAA^{\mathsf T})
                   \leq\sum_{j=1}^s\sigma_j(A)^2.
\]
Indeed, let $\lambda_1\geq\cdots\geq\lambda_m\geq0$ be the
eigenvalues of $AA^{\mathsf T}$, including zero eigenvalues.  In an
orthonormal eigenbasis the diagonal entries $p_i$ of $P_L$ satisfy
$0\leq p_i\leq1$ and $\sum_i p_i=\dim L\leq s$.  Hence
\[
 \sum_{i=1}^{m}\lambda_i p_i
 \leq\sum_{i=1}^{s}\lambda_i p_i+
            \lambda_s\sum_{i=s+1}^{m}p_i
 \leq\sum_{i=1}^{s}\lambda_i.
\]
The same formula applies when $s=m$, with an empty second sum.
Equality in \eqref{eq:Gs-variational} is obtained by taking the first
$s$ terms of a singular value decomposition of $A$ and normalising
in Frobenius, unless $A=0$, when the assertion is immediate.

The rank constraint is closed, since it is expressed by the vanishing
of minors.  The set in \eqref{eq:Gs-variational} is therefore compact;
it is centrally symmetric and contains all simple Frobenius unit
matrices.  Its support function is subadditive and absolutely
homogeneous, and it vanishes only at zero, since these simple matrices
span $V$.  Thus $G_s$ is a norm.  If $C$ is the convex hull of that set,
then $C$ is compact and $B_{G_s}=C^\circ$.  The finite-dimensional
bipolar identity gives $B_{G_s^\circ}=C$, proving
\eqref{eq:rho-atomic}.
\end{proof}

The norm in \eqref{eq:rho-atomic} is the spectral $s$-support norm
of \cite[Proposition~18]{McDonaldPontilStamos2016}.  The description
is also a special case of the low-rank inducing construction in
\cite{GrusslerGiselsson2018}.  We have included the proof to make
explicit the duality used in the extremal argument.

\subsection{A minimal sequence of simple reflections}

\begin{samepage}
\begin{lemma}\label{lem:collapse}
Let $A$ have rank $s\geq1$.  The minimum number of simple reflections
needed to transform $A$ into a simple matrix is $s-1$.  This minimum
can be realised by reflections with mutually orthogonal simple unit
directions $e_2,\ldots,e_s$, and the resulting matrix has Frobenius
norm $\nF A$.  Consequently, for every $\alpha\in\Ccal_K$,
\begin{equation}\label{eq:rank-bound}
 K^{-(s-1)}\nF A\leq\alpha(A)\leq K^{s-1}\nF A.
\end{equation}
\end{lemma}
\end{samepage}

\begin{proof}
The case $s=1$ uses the empty product of reflections.  Suppose $s\geq2$
and choose a singular value decomposition
\[
 A=\sum_{j=1}^s\sigma_j u_jv_j^{\mathsf T},
 \quad
 e_j=\frac{u_j-u_1}{\sqrt2}v_j^{\mathsf T}\quad(2\leq j\leq s).
\]
Each $e_j$ is simple, and orthonormality of the singular vectors gives
\[
 \langle e_j,e_\ell\rangle_{\mathrm F}
 =\frac12\langle u_j-u_1,u_\ell-u_1\rangle
             \langle v_j,v_\ell\rangle=\delta_{j\ell}.
\]
Moreover,
\begin{align*}
 R_{e_j}(\sigma_j u_jv_j^{\mathsf T})
     &=\sigma_j u_jv_j^{\mathsf T}
          -\sigma_j(u_j-u_1)v_j^{\mathsf T}
       =\sigma_j u_1v_j^{\mathsf T},\\[7pt]
 R_{e_j}(u_iv_i^{\mathsf T})&=u_iv_i^{\mathsf T}
       \quad(i\ne j).
\end{align*}
The same reflection fixes $u_1v_i^{\mathsf T}$ for $i\ne j$.
Consequently, after the reflections with indices $2,\ldots,j$,
the matrix is
\[
 u_1\left(\sum_{i=1}^{j}\sigma_i v_i\right)^{\mathsf T}
       +\sum_{i=j+1}^{s}\sigma_i u_iv_i^{\mathsf T}.
\]
The reflections commute because their defining directions are
orthogonal.  Taking $j=s$ yields
\begin{equation}\label{eq:collapsed-matrix}
 R_{e_s}\cdots R_{e_2}A
       =u_1\left(\sum_{j=1}^s\sigma_jv_j\right)^{\mathsf T}.
\end{equation}
The resulting matrix is simple and has Frobenius norm $\nF A$.
Its $\alpha$-norm is therefore also $\nF A$.
Applying the bound $\|R_{e_j}\|_\alpha\leq K$ to this sequence and
then to its inverse proves both inequalities in \eqref{eq:rank-bound}.
Finally, \eqref{eq:reflection-basic} shows that a product of $q$ simple
reflections decreases rank by at most $q$.  Thus $q\geq s-1$ is necessary.
The construction attains that bound.
\end{proof}

Figure~\ref{fig:collapse} displays the construction when $s=3$.
Thus $s-1$ is the exact reflection length.  This explains the exponent
in \eqref{eq:rank-bound}; sharpness of the ensuing norm envelopes still
requires the admissibility argument below.

\begin{figure}[H]
\centering
\begin{tikzpicture}[mathfig]
  \node[inner sep=2pt,minimum width=2.7cm] (A0) at (0,0)
    {$\begin{pmatrix}\sigma_1&0&0\\[7pt]0&\sigma_2&0\\[7pt]0&0&\sigma_3\end{pmatrix}$};
  \node[inner sep=2pt,minimum width=2.7cm] (A1) at (4.20,0)
    {$\begin{pmatrix}\sigma_1&\sigma_2&0\\[7pt]0&0&0\\[7pt]0&0&\sigma_3\end{pmatrix}$};
  \node[inner sep=2pt,minimum width=2.7cm] (A2) at (8.40,0)
    {$\begin{pmatrix}\sigma_1&\sigma_2&\sigma_3\\[7pt]0&0&0\\[7pt]0&0&0\end{pmatrix}$};
  \draw[->,line width=.7pt,shorten <=5pt,shorten >=5pt]
    (A0.east)--node[above=5pt,inner sep=1pt] {$R_{e_2}$}(A1.west);
  \draw[->,line width=.7pt,shorten <=5pt,shorten >=5pt]
    (A1.east)--node[above=5pt,inner sep=1pt] {$R_{e_3}$}(A2.west);
  \node[below=7pt of A0.south,inner sep=1pt] (r0) {$\rank A_0=3$};
  \node[below=7pt of A1.south,inner sep=1pt] (r1) {$\rank A_1=2$};
  \node[below=7pt of A2.south,inner sep=1pt] (r2) {$\rank A_2=1$};
  \node[below=14pt of r1.south,inner sep=1pt]
    {$\|A_0\|_{\mathrm F}=\|A_1\|_{\mathrm F}=\|A_2\|_{\mathrm F}
      =\sqrt{\sigma_1^2+\sigma_2^2+\sigma_3^2}$};
\end{tikzpicture}
\caption{The minimal rank-reduction sequence of
Lemma~\ref{lem:collapse}.  The matrices $A_0,A_1,A_2$ are displayed
from left to right in singular-vector coordinates, with
$\sigma_1,\sigma_2,\sigma_3>0$.  The directions are
$e_j=(u_j-u_1)v_j^{\mathsf T}/\sqrt2$.  Each step transfers one column
to the first left singular direction and preserves Frobenius norm.}
\label{fig:collapse}
\end{figure}

\subsection{Proof of Theorem~\ref{thm:envelopes}}

\begin{proof}
\emph{Necessary bounds.}
Let $\alpha\in\Ccal_K$.  By \eqref{eq:kappa-duality}, its dual
satisfies the same reflection bound.  For $B\ne0$ of rank $t\leq s$,
Lemma~\ref{lem:collapse} gives
\[
 \alpha^\circ(B)\leq K^{t-1}\nF B\leq K^{s-1}\nF B.
\]
The last bound also holds for $B=0$.
Consequently
\[
 |\ip{A}{B}_{\mathrm F}|
       \leq K^{s-1}\alpha(A)\nF B,
\]
and Lemma~\ref{lem:variational} yields
\begin{equation}\label{eq:all-lower-bounds}
 \alpha(A)\geq K^{-(s-1)}G_s(A),\quad 1\leq s\leq r.
\end{equation}
Taking the maximum proves $\beta_K\leq\alpha$.
Applying this conclusion to $\alpha^\circ$ gives
$\beta_K\leq\alpha^\circ$, and duality reverses this inequality to give
$\alpha\leq\beta_K^\circ$.
This establishes necessity, but does not yet prove that the bounds
are achievable.

\emph{Admissibility.}
It remains to show that the two envelopes themselves are admissible.
The maximum in \eqref{eq:Gs} is a norm and satisfies
\begin{equation}\label{eq:beta-between}
 \varepsilon\leq\beta_K\leq\nn{\cdot}_{\mathrm F}\leq\pi.
\end{equation}
Thus $\beta_K$ is a reasonable cross-norm, as is its dual.
For a simple unit $e$, the matrix $R_eB$ has rank at most $s+1$
whenever $\rank B\leq s$, and $\nF{R_eB}=\nF B$.
Using self-adjointness and \eqref{eq:Gs-variational}, we obtain
\begin{align}
 G_s(R_eA)
 &=\max_{\rank B\leq s,\,\nF B\leq1}
                   |\ip{A}{R_eB}_{\mathrm F}|\notag\\[7pt]
 &\leq G_{\min\{s+1,r\}}(A).
 \label{eq:Gs-rank-growth}
\end{align}
For $s<r$, multiplication by $K^{-(s-1)}$ bounds the right-hand side
by $K\beta_K(A)$.  For $s=r$ it is bounded by $\beta_K(A)$.
Taking the maximum over $s$ proves
\[
 \beta_K(R_eA)\leq K\beta_K(A).
\]
Equation~\eqref{eq:kappa-duality} proves admissibility of the dual.
This establishes \eqref{eq:main-envelopes} and the claimed extremality.

\emph{The dual ball.}
Finally,
\[
 B_{\beta_K}=\bigcap_{s=1}^r K^{s-1}B_{G_s}.
\]
The polar of the intersection is the closed convex hull of the union
of the polars.  Here
$(K^{s-1}B_{G_s})^\circ=K^{-(s-1)}B_{\rho_s}$.
The union is finite and compact, and its convex hull is compact in
finite dimensions.  Hence no additional closure is required, proving
\eqref{eq:main-ball}.  Finally $\beta_K$ is orthogonally invariant because
it depends only on singular values; invariance of its dual follows by
changing variables in \eqref{eq:dual-norm}.
\end{proof}

\begin{corollary}[Endpoint identities and their exact reflection constants]
\label{cor:endpoints}
At $K=1$, both endpoint norms equal Frobenius.  For $K\geq\sqrt2$,
$\beta_K=\varepsilon$ and $\beta_K^\circ=\pi$.
If $r\geq2$, then
\begin{equation}\label{eq:endpoint-kappa-exact}
 \kappa(\beta_K)=\kappa(\beta_K^\circ)=\min\{K,\sqrt2\}.
\end{equation}
If $r=1$, both norms are Frobenius and both reflection constants equal one.
\end{corollary}

\begin{proof}
For $K=1$, the maximum in \eqref{eq:Gs} is $G_r$.
For $K\geq\sqrt2$, use $G_s\leq\sqrt{s}\,\varepsilon$ and
$s\leq2^{s-1}\leq K^{2(s-1)}$.  Every term in the maximum is at
most $\varepsilon$, and the first term is $\varepsilon$.
Duality gives the corresponding identities for $\beta_K^\circ$.

Suppose $r\geq2$.  Choose orthonormal pairs $u_1,u_2$ and $v_1,v_2$, and set
\[
 B=\frac{u_1v_1^{\mathsf T}+u_2v_2^{\mathsf T}}{\sqrt2},\quad
 e=\frac{u_2-u_1}{\sqrt2}v_2^{\mathsf T},\quad A=R_eB.
\]
Then $A=u_1(v_1+v_2)^{\mathsf T}/\sqrt2$ is simple and unit in
Frobenius.  Hence
\[
 \beta_K(A)=1,\quad
 \beta_K(B)=\max\{2^{-1/2},K^{-1}\}.
\]
Terms with $s>2$, when present, are no larger than the term $s=2$.
The quotient $\beta_K(R_eB)/\beta_K(B)$ is therefore
$\min\{K,\sqrt2\}$.  For $K\leq\sqrt2$ the reverse inequality follows
from Theorem~\ref{thm:envelopes}.  For $K\geq\sqrt2$, the identity
$\beta_K=G_1$ and \eqref{eq:Gs-rank-growth} give
$G_1(R_eX)\leq G_2(X)\leq\sqrt2G_1(X)$ for all $X$.
This proves \eqref{eq:endpoint-kappa-exact}; duality gives the same
constant for $\beta_K^\circ$.  The case $r=1$ is immediate because
every nonzero matrix is simple.
\end{proof}

\begin{remark}[The envelope inequalities are not sufficient]
\label{rem:intermediate-counterexample}
The distinction after Theorem~\ref{thm:envelopes} is strict, already on
$\R^{2\times2}$.  Fix $1<K\leq\sqrt2$ and define
\[
 \gamma_K(A)=\max\left\{\beta_K(A),
                         \frac{K}{\sqrt2}|\tr A|\right\}.
\]
Since $\beta_K((K/\sqrt2)I_2)=1$, the dual inequality implies
$(K/\sqrt2)|\tr A|\leq\beta_K^\circ(A)$.  Thus
$\beta_K\leq\gamma_K\leq\beta_K^\circ$, and $\gamma_K$ is a
reasonable cross-norm.  Nevertheless, with $D=\operatorname{diag}(-1,1)$,
\[
 R_{E_{11}}D=I_2,\quad
 \gamma_K(D)=\frac{\sqrt2}{K},\quad
 \gamma_K(I_2)=\sqrt2K.
\]
Consequently $\kappa(\gamma_K)\geq K^2>K$.
In particular, the two norm inequalities cannot replace the reflection
constraint in the definition of $\Ccal_K$.
\end{remark}

\subsection{Invariance and the metric mapping property}

The same formulas define $G_s$, $\rho_s$, $\beta_K$ and
$\beta_K^\circ$ in different finite dimensions.  If needed, zero singular
values are appended and $G_s=\|\cdot\|_{\mathrm F}$ once $s$ exceeds the
smaller dimension.

\begin{samepage}
\begin{proposition}\label{prop:uniformity}
For linear maps $T:\R^m\to\R^{m'}$ and $S:\R^n\to\R^{n'}$,
\begin{equation}\label{eq:metric-mapping}
 \gamma(TAS^{\mathsf T})\leq\nOp T\nOp S\,\gamma(A)
 \quad(A\in\R^{m\times n}),
\end{equation}
where $\gamma$ is any of $G_s$, $\rho_s$, $\beta_K$, or $\beta_K^\circ$,
with its domain and target dimensions understood.  Consequently the
endpoint bounds remain sharp within the class of uniform cross-norms
on real Hilbert factors.
\end{proposition}
\end{samepage}

\begin{proof}
For $1\leq j\leq r$,
\[
 \sigma_j(A)=\min_{\rank B<j}\nOp{A-B}.
\]
SVD truncation proves one inequality.  For the other, any $B$ of rank
less than $j$ annihilates a unit vector in the span of the first $j$
right singular vectors of $A$; on that span $\|Av\|_2\geq\sigma_j(A)$.
Applying the formula to $TAS^{\mathsf T}$ gives
\[
 \sigma_j(TAS^{\mathsf T})\leq\nOp T\nOp S\,\sigma_j(A).
\]
The assertion holds also for padded singular values, since multiplication
cannot increase rank.  Summing squares proves \eqref{eq:metric-mapping}
for $G_s$, and taking the weighted maximum proves it for $\beta_K$.
Additional terms after all nonzero singular values have been included
do not increase that maximum, because $K\geq1$.

For either dual norm, write $\gamma=\eta^\circ$, where $\eta=G_s$ or
$\eta=\beta_K$, and use
\[
 \ip{TAS^{\mathsf T}}{B}_{\mathrm F}
       =\ip{A}{T^{\mathsf T}BS}_{\mathrm F}.
\]
The inequality already proved, applied to the adjoint maps, gives
\[
 \eta(T^{\mathsf T}BS)\leq\nOp T\nOp S\,\eta(B).
\]
Taking the supremum over $\eta(B)\leq1$ proves the dual assertion.
\end{proof}

\section{The exact stability constant and its transitions}
\label{sec:stability}

We prove Theorem~\ref{thm:sharp} and record the dependence of its
constant on the dimension and on the prescribed error.

\subsection{Proof of Theorem~\ref{thm:sharp}}

\begin{proof}

Set
\begin{equation}\label{eq:Lr}
 L_r(K)=\max_{1\leq s\leq r}\frac{\sqrt s}{K^{s-1}}.
\end{equation}
For a decreasing sequence of nonnegative numbers, the average of its
first $s$ terms is at least the average of all $r$ terms.  Applied to
$\sigma_j(A)^2$, this gives
\[
 G_s(A)\geq\sqrt{\frac sr}\,\nF A.
\]
Hence
\[
 \beta_K(A)\geq\frac{L_r(K)}{\sqrt r}\nF A.
\]
Theorem~\ref{thm:envelopes}, followed by the same estimate for the
dual norm, implies
\begin{equation}\label{eq:sharp-two-sided}
 \frac{L_r(K)}{\sqrt r}\nF A
       \leq\alpha(A)\leq
       \frac{\sqrt r}{L_r(K)}\nF A,
       \quad\alpha\in\Ccal_K.
\end{equation}
The second inequality can also be seen directly by dualising the
lower bound $\alpha^\circ\geq(L_r(K)/\sqrt r)\nn{\cdot}_{\mathrm F}$.

Let $J_r$ denote the rectangular diagonal matrix with its first $r$
diagonal entries equal to one.  Then
\begin{equation}\label{eq:flat-extremisers}
 \nF{J_r}=\sqrt r,\quad
 \beta_K(J_r)=L_r(K),\quad
 \beta_K^\circ(J_r)=\frac r{L_r(K)}.
\end{equation}
For the last equality, the dual pairing gives the lower bound
$r/\beta_K(J_r)$, whereas \eqref{eq:sharp-two-sided} gives the
opposite bound.  Both extreme ratios in
Theorem~\ref{thm:sharp} are therefore attained, at the corresponding
endpoint norms.  Orthogonal invariance and homogeneity of the endpoint norms give the
same equalities for every matrix with $r$ equal nonzero singular values.
Since $\sqrt r/L_r(K)$ is the expression in \eqref{eq:sharp-value},
this proves the ambient-dimension assertion.

There is a useful intrinsic-rank version.  If $A$ has rank $t$, restrict
$\alpha$ to the product of the spans of its left and right singular
vectors.  The injective and projective norms restrict to their usual values on
this smaller matrix space, because its nonzero singular values are
unchanged.  Hence the restriction of $\alpha$ is reasonable.  Every
simple reflection in that space preserves it and is the restriction
of the same ambient reflection, so its operator norm is at most $K$.  The preceding result, now in dimension $t\times t$,
gives
\begin{equation}\label{eq:intrinsic-rank}
 \Dcal_t(K)^{-1}\nF A\leq\alpha(A)\leq\Dcal_t(K)\nF A.
\end{equation}
This argument does not rotate the norm: it restricts it to a
Euclidean tensor subspace.  It is therefore valid without an
invariance hypothesis on $\alpha$.
The zero matrix, omitted from the rank statement, satisfies every bound
trivially.
\end{proof}

\subsection{The active rank}

\begin{samepage}
\begin{proposition}\label{prop:active-rank}
If $r=1$, then $\Dcal_r(K)=1$ for every $K\geq1$.
For $r\geq2$, $\Dcal_r(1)=1$, and for $K>1$ an index attaining the
minimum is
\begin{equation}\label{eq:active-rank}
 s_* =\min\left\{r,\left\lceil\frac1{K^2-1}\right\rceil\right\}.
\end{equation}
If $(K^2-1)^{-1}=j$ is an integer with $1\leq j<r$, both $j$ and
$j+1$ attain the minimum.  In particular,
\begin{align}
 \Dcal_r(K)&=K^{r-1},
       &&1\leq K\leq\sqrt{\frac r{r-1}},\label{eq:local-stability}\\[7pt]
 \Dcal_r(K)&=\sqrt r,
       &&K\geq\sqrt2.\label{eq:saturation}
\end{align}
\end{proposition}
\end{samepage}

\begin{proof}
Put $f_s(K)=K^{s-1}\sqrt{r/s}$.  Consecutive terms satisfy
\[
 \frac{f_{s+1}(K)}{f_s(K)}=K\sqrt{\frac{s}{s+1}}.
\]
This ratio is less than, equal to, or greater than one according as
$s$ is less than, equal to, or greater than $(K^2-1)^{-1}$.
The assertions follow, including the cases where the finite index
range cuts off the minimum.
\end{proof}

The parameter in \eqref{eq:active-rank} is the rank of the active
spectral constraint, not necessarily the rank of the matrix at which
the sharp distortion is attained.  The matrices $J_r$ attain it for
all values of $K$.
For fixed $r$, \eqref{eq:local-stability} gives the exact local law
\begin{equation}\label{eq:local-expansion}
 \Dcal_r(1+\delta)-1=(r-1)\delta+O_r(\delta^2)
                      \quad(\delta\downarrow0).
\end{equation}
In logarithmic coordinates the law is piecewise affine:
\begin{equation}\label{eq:log-envelope}
 \log\Dcal_r(e^t)=\min_{1\leq s\leq r}
                 \left\{(s-1)t+\frac12\log\frac rs\right\}.
\end{equation}
The successive slopes decrease from $r-1$ to zero, so this function
is concave.

\begin{figure}[H]
\centering
\begin{tikzpicture}[mathfig]
\begin{axis}[
  width=12.5cm,height=6.5cm,
  xmin=0,xmax=.43,ymin=0,ymax=.79,
  xlabel={$t=\log K$},ylabel={$\log\Dcal_4(e^t)$},
  axis lines=left,axis line style={line width=.5pt},
  tick style={line width=.4pt},
  tick label style={font=\small},label style={font=\small},
  xlabel style={at={(axis description cs:1,-.09)},anchor=north east},
  ylabel style={at={(axis description cs:-.105,.5)},anchor=south},
  xtick={0,.143841036226,.202732554054,.346573590280},
  xticklabels={$0$,$\tau_4$,$\tau_3$,$\tau_2$},
  ytick={0,.346573590280,.693147180560},
  yticklabels={$0$,$\frac12\log2$,$\frac12\log4$},
  enlargelimits=false,clip=true,
  legend style={font=\small,draw=none,fill=white,
       at={(.97,.17)},anchor=south east,inner sep=3pt},
  legend cell align=left,
]
  \addplot[black!45,densely dashed,line width=.5pt,domain=0:.265,samples=2] {3*x};
  \addlegendentry{affine constraints}
  \addplot[forget plot,black!45,densely dashed,line width=.5pt,domain=0:.325,samples=2] {2*x+ln(4/3)/2};
  \addplot[forget plot,black!45,densely dashed,line width=.5pt,domain=0:.43,samples=2] {x+ln(2)/2};
  \addplot[forget plot,black!45,densely dashed,line width=.5pt,domain=0:.43,samples=2] {ln(4)/2};
  \addplot[forget plot,black!30,densely dotted,line width=.5pt] coordinates
     {(.143841036226,0) (.143841036226,.431523108678)};
  \addplot[forget plot,black!30,densely dotted,line width=.5pt] coordinates
     {(.202732554054,0) (.202732554054,.549306144334)};
  \addplot[forget plot,black!30,densely dotted,line width=.5pt] coordinates
     {(.346573590280,0) (.346573590280,.693147180560)};
  \addplot[black,line width=1.05pt] coordinates
     {(0,0) (.143841036226,.431523108678)
      (.202732554054,.549306144334)
      (.346573590280,.693147180560) (.43,.693147180560)};
  \addlegendentry{sharp envelope}
  \addplot[forget plot,only marks,mark=*,mark size=1.5pt] coordinates
     {(.143841036226,.431523108678)
      (.202732554054,.549306144334)
      (.346573590280,.693147180560)};
\end{axis}
\end{tikzpicture}
\caption{The exact stability law in logarithmic coordinates for $r=4$.
The solid curve is the lower envelope in \eqref{eq:log-envelope}.
The three transition points are $\tau_4,\tau_3,\tau_2$ from
\eqref{eq:transition-points}; the successive slopes are $3,2,1,0$.
All line segments and vertices are determined by the exact formula.}
\label{fig:stability}
\end{figure}
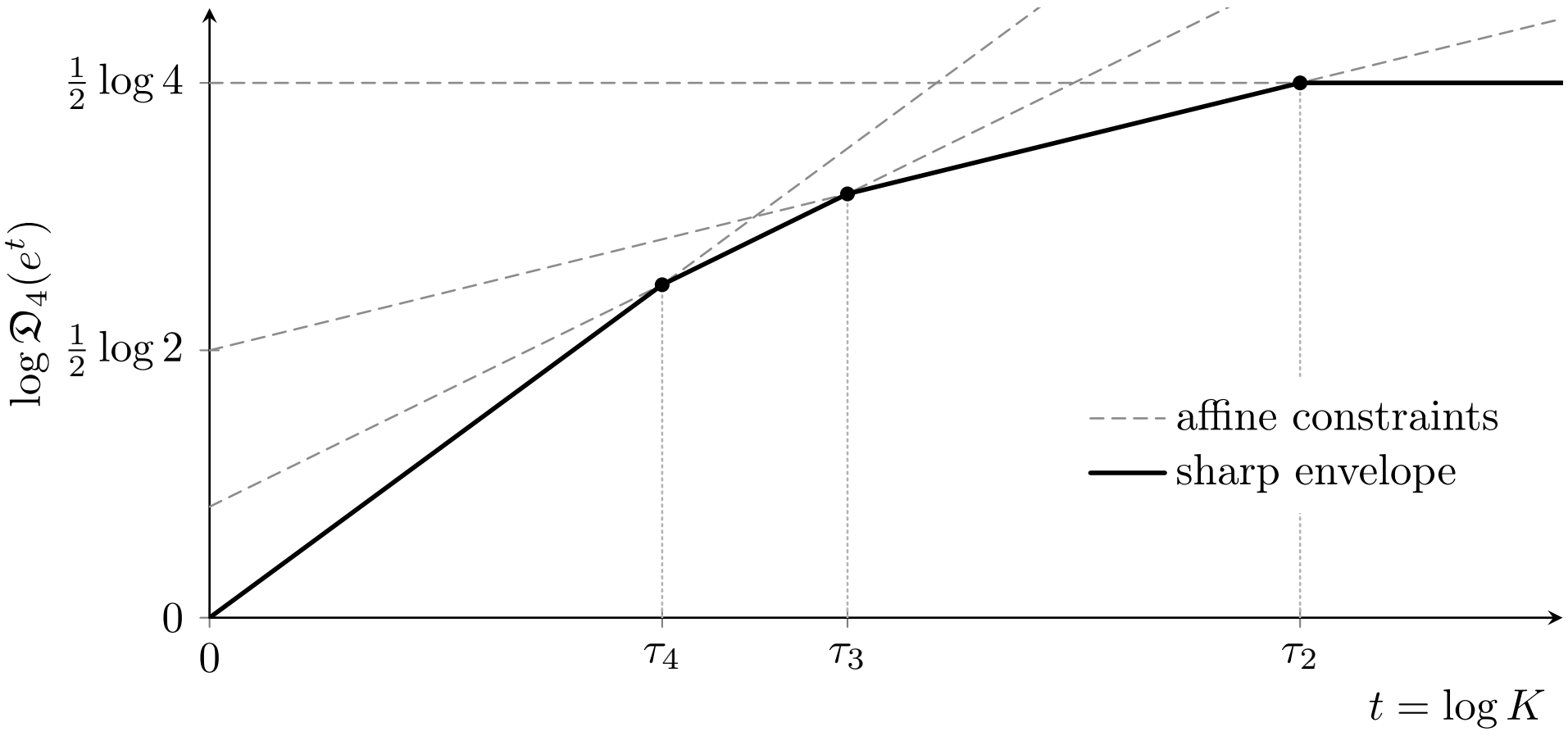

For reference, put
\begin{equation}\label{eq:transition-points}
 \tau_s=\frac12\log\frac{s}{s-1}\quad(s\geq2).
\end{equation}
For $2\leq s\leq r$, the active index changes from $s$ to $s-1$
at $t=\tau_s$.  Figure~\ref{fig:stability} shows all transitions for $r=4$.

\subsection{Absence of a dimension-free modulus}

For every fixed $K>1$, the active index in
\eqref{eq:active-rank} is independent of $r$ once $r$ is sufficiently
large.  Consequently,
\begin{equation}\label{eq:no-dimension-free}
 \Dcal_r(K)=\frac{K^{s_*-1}}{\sqrt{s_*}}\sqrt r
          \longrightarrow\infty\quad(r\longrightarrow\infty).
\end{equation}
Thus a reflection bound arbitrarily close to one cannot imply
closeness to Frobenius with a constant independent of dimension.
This is not a loss in the proof: the endpoint norms and the matrices
$J_r$ attain the stated growth.

Section~\ref{sec:support} gives a separate obstruction to Hilbertian
isomorphism in infinite-dimensional completions.

\section{Spectral support norms and near-exact reduction}
\label{sec:support}

The spectral $k$-support norms, recalled in \eqref{eq:rho-atomic},
provide explicit examples for which the reflection constant can be
calculated.  Their behaviour also distinguishes finite-rank estimates
from a dimension-independent stability bound.

\begin{samepage}
\begin{lemma}\label{lem:support-estimates}
For $1\leq k\leq r$,
\begin{equation}\label{eq:support-sandwich}
 \nF A\leq\rho_k(A)\leq\nTr A,
 \quad \frac1{\sqrt k}\nTr A\leq\rho_k(A).
\end{equation}
If $\rank A\leq k$, then $\rho_k(A)=\nF A$.
If $\rank A=l\geq k$, then
\begin{equation}\label{eq:support-rank-bound}
 \rho_k(A)\leq\sqrt{\frac lk}\,\nF A.
\end{equation}
For a rectangular diagonal matrix $J_l$ with $l\geq k$ unit diagonal
entries,
\begin{equation}\label{eq:support-flat}
 \rho_k(J_l)=\frac l{\sqrt k}.
\end{equation}
\end{lemma}
\end{samepage}

\begin{proof}
The atomic ball in \eqref{eq:rho-atomic} is contained in the
Frobenius unit ball and contains every rank-one Frobenius unit
matrix.  This gives the first two bounds and equality on matrices
of rank at most $k$.  Every atom $B$ satisfies
$\nTr B\leq\sqrt k\nF B\leq\sqrt k$, proving the remaining bound
in \eqref{eq:support-sandwich} by convexity.

For \eqref{eq:support-rank-bound}, write
$A=\sum_{j=1}^l\sigma_j u_jv_j^{\mathsf T}$ and let $J$ be uniform
among the $k$-element subsets of $\{1,\ldots,l\}$.
Set $A_J=\sum_{j\in J}\sigma_j u_jv_j^{\mathsf T}$.  Then
\[
 \mathbb E A_J=\frac kl A,\quad
 \mathbb E\nF{A_J}^{2}=\frac kl\nF A^{2}.
\]
The triangle inequality, equality of $\rho_k$ and Frobenius on
$A_J$, and Cauchy--Schwarz give
\[
 \rho_k(A)\leq\frac lk\mathbb E\rho_k(A_J)
       =\frac lk\mathbb E\nF{A_J}
       \leq\sqrt{\frac lk}\nF A.
\]
For $J_l$, this agrees with the lower nuclear bound, proving
\eqref{eq:support-flat}.
\end{proof}

\Needspace{10\baselineskip}
\begin{samepage}
\begin{theorem}\label{thm:support-kappa}
For $1\leq k<r$,
\begin{equation}\label{eq:support-kappa}
 \kappa(\rho_k)=\kappa(G_k)=\sqrt{1+\frac1k}.
\end{equation}
For $k=r$, both constants equal one.  In particular, if $r\geq2$,
\begin{equation}\label{eq:pi-epsilon-kappa}
 \kappa(\pi)=\kappa(\varepsilon)=\sqrt2.
\end{equation}
\end{theorem}
\end{samepage}

\begin{proof}
A simple reflection carries an atom of $B_{\rho_k}$ into a matrix
of rank at most $k+1$ with the same Frobenius norm.  By
\eqref{eq:support-rank-bound}, the image has $\rho_k$-norm at most
$\sqrt{(k+1)/k}$.  Convexity gives this bound on the whole unit ball.

For equality, choose orthonormal vectors $u_1,\ldots,u_{k+1}$ and
$v_1,\ldots,v_{k+1}$ and put
\[
 B=\frac1{\sqrt{k+1}}\sum_{j=1}^{k+1}u_jv_j^{\mathsf T},
 \quad e=\frac{u_2-u_1}{\sqrt2}v_2^{\mathsf T},\quad A=R_eB.
\]
Explicitly,
\[
 A=\frac1{\sqrt{k+1}}\left[
       u_1(v_1+v_2)^{\mathsf T}
       +\sum_{j=3}^{k+1}u_jv_j^{\mathsf T}\right].
\]
The sum is empty when $k=1$.  The displayed left vectors and the
corresponding right vectors are linearly independent, so $\rank A=k$.
Frobenius norm is preserved, and hence $\nF A=\nF B=1$.
Therefore $\rho_k(A)=1$ and
$\rho_k(B)=\sqrt{(k+1)/k}$ by \eqref{eq:support-flat}.
Since $R_eA=B$, the upper bound is attained.
Duality gives the assertion for $G_k$.
For $k=r$, both norms are Frobenius.  Finally $\rho_1=\pi$ and
$G_1=\varepsilon$.
\end{proof}

These examples recover the saturation threshold in
\eqref{eq:saturation}.  They also show that the extremal value of a
reflection can be attained by changing the rank by exactly one;
there is no need for a limiting argument.

\subsection{Infinite-dimensional completions}

Let $H_1,H_2$ be infinite-dimensional real Hilbert spaces, and fix
$k\geq1$.  A tensor in $H_1\otimes H_2$ defines a finite-rank operator
from $H_2$ to $H_1$, so its singular values and Frobenius norm are well
defined.  We first justify using the finite-dimensional norms without
an ambient-dimension ambiguity.

If $E_i\subset F_i\subset H_i$ are finite-dimensional, the inclusions
and their orthogonal projections are contractions.  Applying
Proposition~\ref{prop:uniformity} first to the inclusions and then to the
projections shows that the $\rho_k$-norm on $F_1\otimes F_2$ restricts
isometrically to the norm on $E_1\otimes E_2$.  Here $\rho_k$ is interpreted
as Frobenius if $k$ exceeds the smaller dimension.  Any two finite
tensor subspaces lie in a common larger one.  Thus these compatible
norms define a norm $\rho_k$ on the entire algebraic product.

By \eqref{eq:support-sandwich},
\begin{equation}\label{eq:infinite-equivalence}
 \frac1{\sqrt k}\pi\leq\rho_k\leq\pi.
\end{equation}
The reflection estimate is also inherited from a finite tensor subspace
containing both the tensor under consideration and the reflecting
direction.  The equality construction in
Theorem~\ref{thm:support-kappa} occurs in dimension $(k+1)\times(k+1)$.
Consequently all these reflections extend to the completion and their
supremum norm is exactly $\sqrt{1+1/k}$.
Since $Q_e=(I-R_e)/2$, the line projections extend as well, and
Corollary~\ref{cor:approximate-selection} applies on the completion.

The equivalent norms in \eqref{eq:infinite-equivalence} have isomorphic
completions.  The resulting space is therefore isomorphic to the
projective Hilbert tensor product, identified with trace-class operators
from $H_2$ to $H_1$; see \cite{Ryan2002,Schatten1950}.  The obstruction
to Hilbertian isomorphism can also be seen directly.  Choose
orthonormal sequences $(u_j)\subset H_1$ and $(v_j)\subset H_2$.
For every finitely supported scalar sequence $(a_j)$,
\[
 \frac1{\sqrt k}\sum_j|a_j|
 \leq\rho_k\left(\sum_j a_j u_j\otimes v_j\right)
 \leq\sum_j|a_j|.
\]
The corresponding map from finitely supported sequences extends to an
isomorphism of $\ell_1$ onto the closed span of these diagonal tensors.
In particular, the completion contains a closed nonreflexive subspace
and cannot be isomorphic to a Hilbert space.  Nevertheless, the
reflection constant of this family of norms tends to one as $k$ tends
to infinity.

The exact rigidity theorem and the stability theorem thus describe
different phenomena.  Exact reduction forces the Hilbert norm.  A fixed
positive loss, however small, allows a distortion which grows with rank,
and in infinite dimensions does not even force Hilbertian isomorphism.

\renewcommand{\bibliofont}{\small}
\bibliographystyle{amsplain}
\providecommand{\bysame}{\leavevmode\hbox to3em{\hrulefill}\thinspace}
\providecommand{\MR}{\relax\ifhmode\unskip\space\fi MR }
\providecommand{\MRhref}[2]{%
  \href{http://www.ams.org/mathscinet-getitem?mr=#1}{#2}
}
\providecommand{\href}[2]{#2}

\end{document}